\documentclass{aomart}
\usepackage{mathtools,amssymb,enumitem,microtype,tikz-cd}
\hypersetup{hidelinks,pdfauthor={Yi Li},
  pdfsubject={Exceptional polynomials over finite fields of characteristic p}}
\doinumber{}
\copyrightnote{}
\publicationyear{}
\volumenumber{}
\issuenumber{}
\fancypagestyle{firstpage}{%
  \fancyhf{}\fancyfoot[C]{\footnotesize\thepage}}
\setlist[enumerate]{leftmargin=*,itemsep=3pt,topsep=4pt,font=\normalfont}
\numberwithin{equation}{section}
\allowdisplaybreaks[1]
\newtheorem{theorem}{Theorem}[section]
\newtheorem{lemma}[theorem]{Lemma}
\newtheorem{proposition}[theorem]{Proposition}
\newtheorem{corollary}[theorem]{Corollary}
\theoremstyle{remark}
\newtheorem{example}[theorem]{Example}
\newcommand{\F}{\mathbb F}
\newcommand{\Pone}{\mathbb P^1}
\newcommand{\Gal}{\operatorname{Gal}}
\newcommand{\GL}{\operatorname{GL}}
\newcommand{\PGL}{\operatorname{PGL}}
\newcommand{\Fix}{\operatorname{Fix}}
\newcommand{\Ind}{\operatorname{Ind}}
\newcommand{\Tr}{\operatorname{Tr}}
\newcommand{\Norm}{\operatorname{N}}
\newcommand{\Diff}{\operatorname{Diff}}
\newcommand{\bQ}{\overline{\mathbb Q}_\ell}
\newcommand{\kk}{\overline{k}}
\newcommand{\calW}{\mathcal W}

\title[Classification of indecomposable exceptional polynomials]{%
\texorpdfstring{A complete classification of\\
indecomposable exceptional polynomials\\
of degree $p^r$ in characteristic $p$}{A complete classification of
indecomposable exceptional polynomials of degree p\string^r in characteristic p}}
\author{Yi Li}
\givenname{Yi}
\surname{Li}
\address{School of Computer Science, Shanghai Jiao Tong University, Shanghai, China}
\email{yi.li@sjtu.edu.cn}
\date{}

\begin{document}
\begin{abstract}
We classify, up to linear equivalence over the ground field, the
indecomposable exceptional polynomials of degree $p^r$ over finite
fields of characteristic $p$. In the separable case we obtain
additive, subadditive and dihedral families. We give necessary and
sufficient conditions on the parameters in each family and determine
when two parameter choices give equivalent polynomials.

The main geometric result is that the quotient of the Galois closure
by its translation group $V$ has genus zero. To prove it, we attach a
cyclic cover of degree $p$ to each nonzero orbit in the dual of $V$.
The two curves in this cover have equal genus, and total ramification
of the original polynomial at infinity forces both to be rational.
It follows that inertia at infinity on the translation quotient and
the full geometric point stabilizer have the same orbits on the dual.
This equality allows us to apply McConnel's theorem on finite fields
and determine the ramification of the translation quotient.
\end{abstract}
\maketitle

\section{Introduction}\label{sec:intro}

\subsection{The classification problem}
Let $k=\F_{q_0}$ be a finite field of characteristic $p$ and let
$\kk$ be an algebraic closure of $k$. A polynomial $f\in k[X]$ is
\emph{exceptional} if it permutes $\F_{q_0^m}$ for infinitely many
positive integers $m$. It may also fail to permute infinitely many
extensions. For example, the polynomial
\[
                    X^4+X^2+X=X(X^3+X+1)
\]
permutes $\F_{2^m}$ precisely when $3\nmid m$. Indeed, the polynomial
defines an $\F_2$-linear map, and its three nonzero roots have degree
three over $\F_2$.

A polynomial of degree greater than one is \emph{indecomposable over
$k$} if every decomposition $f=g\circ h$ in $k[X]$ has a factor of
degree one. Each factor of an exceptional polynomial permutes every
finite extension on which the composition is a permutation. This
reduces the classification problem to indecomposable polynomials.
We call $f$ and $g$ \emph{$k$-linearly equivalent} if
$f=\ell_1\circ g\circ\ell_2$ for degree-one polynomials $\ell_i\in k[X]$.

The monodromy theorem of Fried, Guralnick and Saxl \cite{FGS}
separates the problem into three cases. Guralnick, Rosenberg and
Zieve \cite[Corollary~1.3]{GRZ} completed the classification in the
two cases where the degree is a prime distinct from $p$ or has the form
$p^j(p^j-1)/2$ with $p\in\{2,3\}$ and $j>1$ odd. The remaining
case has degree $p^r$ and affine monodromy. We give a complete
classification in this case.

The geometric question behind the classification concerns the
quotients of a single curve. Suppose that $f$ is separable,
indecomposable over $k$ and exceptional of degree $n=p^r>1$.
Write $t=f(x)$ with $x$ transcendental and let $C$ be the smooth
projective curve of the Galois closure of $\kk(x)/\kk(t)$. After
choosing one root of $f(X)-t$ as origin, the arithmetic and geometric
monodromy groups have the form
\[
 A=V\rtimes H,\qquad G=V\rtimes H_0,\qquad V\simeq\F_p^r.
\]
Here $V$ acts on the roots by translations. The groups $H$
and $H_0$ stabilize the origin in $A$ and $G$, respectively.
The source and target of the polynomial are the projective lines
\[
                  X=C/H_0,\qquad T=C/G.
\]
What can one say about the genus of the other quotient $Y=C/V$?

For additive and subadditive polynomials the whole curve $C$ is
rational. The dihedral examples of Guralnick and M\"uller \cite{GM}
have Galois closures of positive genus, yet their translation
quotients are again rational. Guralnick, Rosenberg and Zieve
\cite[p.~1362]{GRZ} report that Guralnick, M\"uller and Zieve
had determined the possibilities when $g(Y)\le1$. They suggest that
the known families exhaust the affine case. The central question is
therefore whether a translation quotient of higher genus can occur.

\begin{theorem}[The translation quotient]\label{thm:genus-main}
Let $f$ be a separable indecomposable exceptional polynomial of degree
$p^r>1$ over a finite field $k$ of characteristic $p$. With the above
notation,
\[
                             g(C/V)=0.
\]
The geometric point stabilizer $H_0$ is either cyclic of order prime
to $p$ or dihedral of order $2(Q+1)$. In the dihedral case $r=2a$
and $Q=p^a>2$.
\end{theorem}

\subsection{The polynomial families}
We use $\mathrm{Dih}_{2e}$ for the dihedral group of order $2e$ and $\mu_d$
for the group of $d$-th roots of unity in $\kk$. We first describe
the parameters for the cyclic case.

Let $d\mid n-1$ and take a monic separable additive polynomial $L$
of degree $n$ over $k$ of the form
\begin{equation}\label{eq:cycform}
 L(Z)=Z R(Z^d),\qquad S_{d,L}(X)=X R(X)^d,\qquad R\in k[X].
\end{equation}
Here additivity means $L(U+V)=L(U)+L(V)$, or equivalently that $L$
is a linear combination of the monomials $Z^{p^i}$. The identity
$S_{d,L}(Z^d)=L(Z)^d$ expresses $S_{d,L}$ as the map induced by $L$
on the quotient by $\mu_d$. For $d=1$ it gives $L$ itself. For
$d>1$ it gives a subadditive polynomial. The space
\[
 \calW_L=\{w\in\kk:L(w)=0\}
\]
has dimension $r$ over $\F_p$. It is stable under multiplication by
$\mu_d$ and under the Frobenius map $\Phi(w)=w^{q_0}$.

For the dihedral case, let $Q=p^a$ and $n=Q^2$. Recall the Dickson
polynomials in two variables, defined by
\begin{equation}\label{eq:dicksonrec}
 D_0=2,\quad D_1=S,\quad D_j=S D_{j-1}-T D_{j-2}\quad(j\ge2).
\end{equation}
They satisfy
\begin{equation}\label{eq:dicksonsum}
                   D_j(u+v,uv)=u^j+v^j.
\end{equation}
For $m\in k^\times$ put
\begin{equation}\label{eq:mainfamily}
\begin{aligned}
 F_m(X)={}&X^{Q^2}+m^{Q+1}X+m^Q+m^{Q+1}\\
           &-mX D_{Q-1}(X^Q+mX+m,\,mX^{Q+1}).
\end{aligned}
\end{equation}
In odd characteristic this is the family of Guralnick and
M\"uller \cite[Theorem~1.4]{GM}. Section~\ref{sec:formula} derives
the same formula in both characteristics.

\begin{theorem}[Classification over the ground field]\label{thm:main}
Let $k=\F_{q_0}$ have characteristic $p$ and let $n=p^r>1$. A
polynomial of degree $n$ over $k$ is indecomposable over $k$ and
exceptional if and only if it is $k$-linearly equivalent to a
polynomial in the following list.
\begin{enumerate}[label=\textup{(\roman*)}]
\item \emph{Inseparable case.} The polynomial $X^p$ for $r=1$.
\item \emph{Additive and subadditive cases.} The polynomial $S_{d,L}$
of \eqref{eq:cycform}, where $\langle\mu_d,\Phi\rangle$ acts
irreducibly on the $\F_p$-space $\calW_L$ and
\begin{equation}\label{eq:root-test}
              \Phi(w)\notin\mu_d w\quad(0\ne w\in\calW_L).
\end{equation}
Equivalently, the second condition says that zero is the only root of
$S_{d,L}$ in $k$.
\item \emph{Dihedral case.} The polynomial $F_m$ of
\eqref{eq:mainfamily} with
\begin{equation}\label{eq:mainparam}
      r=2a,\qquad Q=p^a>2,\qquad m\in k^\times\setminus(k^\times)^{Q-1}.
\end{equation}
\end{enumerate}
The three cases are disjoint up to linear equivalence. In \textup{(ii)}
two representatives $S_{d,L}$ and $S_{d',L'}$ are $k$-linearly
equivalent precisely when $d'=d$ and, for some $b\in k^\times$,
\begin{equation}\label{eq:cycequiv}
                      S_{d',L'}(X)=b^{-n}S_{d,L}(bX).
\end{equation}
In \textup{(iii)} each polynomial is geometrically indecomposable,
and two representatives are linearly equivalent over $\kk$ precisely
when their parameters agree.
\end{theorem}

\subsection{Arithmetic and geometry}
The distinction between indecomposability over $k$ and over $\kk$
already appears in the example $X^4+X^2+X$. A quadratic decomposition
over $\F_2$ could be normalized to
\[
 (X^2+cX)\circ(X^2+dX)=X^4+(d^2+c)X^2+cdX.
\]
The conditions $cd=1$ and $d^2+c=1$ are incompatible over $\F_2$.
Over $\F_8$, however, a root $\lambda$ of $X^3+X+1$ gives
\[
 X^4+X^2+X=(X^2+\lambda^{-1}X)\circ(X^2+\lambda X).
\]
Each quadratic factor has a nonzero root in $\F_8$, so neither permutes
any finite extension of $\F_8$. This example explains the role of
the ground field in Theorem~\ref{thm:main}. Indecomposability gives
irreducibility of $H$ on $V$, while the curve $C$ carries the action
of the smaller group $G=V\rtimes H_0$.

There is a second difficulty. Exceptionality imposes a fixed-vector
condition on a coset of $H_0$ in $H$. If $\alpha$ induces Frobenius
on the constants, every element of $\alpha H_0$ fixes only the origin.
Many affine groups satisfy this condition. For example, take
$V=\F_{16}^3$ as a vector space over $\F_2$, let
$H_0=\operatorname{SL}_3(2)$, and let $H$ be generated by $H_0$ and
the scalar group $\F_{16}^\times$. Every $H$-invariant subspace is
$\F_{16}$-linear. Applying elementary transvections to any nonzero
vector in it and taking differences gives a coordinate vector, and
then all three coordinate vectors. Thus $H$ is irreducible.
If $c$ generates $\F_{16}^\times$, then $c^{-1}$ has degree four over
$\F_2$, whereas the characteristic polynomial of each $h\in H_0$ has
degree three. Hence $ch$ fixes only zero. The obstruction to this
example comes from the geometry of a polynomial cover, as we will
see in Section~\ref{sec:cyclo}.

\subsection{The proof by dual orbits}
The polynomial map $X\to T$ has just one point above infinity. The
key step is to transfer this property to a family of intermediate
curves that detect the action of $H_0$ on
$V^*=\operatorname{Hom}_{\F_p}(V,\F_p)$.

Fix $0\ne\chi\in V^*$ and put $K=(H_0)_\chi$ and $N_\chi=\ker\chi$.
The map $\chi$ gives a cyclic cover of degree $p$,
\[
        Z'=C/(N_\chi\rtimes K)\longrightarrow
        Z=C/(V\rtimes K)=Y/K.
\]
Two representations of $G$ give complementary information about
this cover. First, the rationality of $X$ implies that $H_0$ has
zero invariant space in the first $\ell$-adic cohomology of $C$.
Decomposing this cohomology under $V$ and using the common stabilizer
of the characters $a\chi$, $a\in\F_p^\times$, gives $g(Z')=g(Z)$.
Riemann--Hurwitz leaves two possibilities. Either both curves are
rational, or both have genus one and the cover is unramified.

Second, inertia at infinity acts transitively on the roots of
$f(X)-t$. Expressing the permutation representation in a Fourier
basis shows that $Z'\to Z$ ramifies over every point of $Z$ above
infinity. This settles the genus question for $Z$ and $Z'$. A
cyclic group of order $p$ acting on a projective line in characteristic
$p$ has exactly one fixed point, so $Z$ has exactly one point above
infinity. If $J$ denotes inertia at infinity in $Y\to T$, the points
of $Z$ above infinity correspond to the $J$-orbits on $H_0\chi$.
We have therefore proved
\[
                      J\chi=H_0\chi\qquad(\chi\in V^*).
\]

This equality connects the local group $J$ to arithmetic
irreducibility. Frobenius at infinity normalizes $J$, so the fixed
space of the wild subgroup of $J$ is stable under $H$. It follows
that $J$ is tame cyclic. Its orbits now determine a partition into
multiplicative cosets in the irreducible case. McConnel's theorem
\cite{McConnel}, in the form proved by Lenstra \cite{Lenstra},
then places $H_0$ in a one-dimensional semilinear group. The
different of $X\to T$ restricts the possible finite inertia groups
sufficiently to force $g(Y)=0$.

Sections~\ref{sec:prelim} and \ref{sec:setup} develop the
ramification and monodromy formulas used in the proof.
Section~\ref{sec:dop} proves the orbit equality.
Sections~\ref{sec:cyclo} and \ref{sec:endgame} deduce the rationality
of $Y$. Sections~\ref{sec:cyclic}--\ref{sec:formula} recover the
polynomials from the two group actions and determine their forms
over $k$.

\section{Curves and group actions}\label{sec:prelim}
\subsection{Quotients of curves}
We use smooth projective curves throughout, taking the smooth
projective model of any affine equation. Over an algebraically closed
field $F$ a finite group $S$ of automorphisms of a curve $B$ defines
a quotient $B/S$ by the rule
\[
                   F(B/S)=F(B)^S.
\]
Thus $B\to B/S$ is Galois of degree $|S|$. If $S_1\le S_2$ the
inclusion of fixed fields gives a map $B/S_1\to B/S_2$ of degree
$[S_2:S_1]$. It is Galois precisely when $S_1$ is normal in $S_2$.

A polynomial of degree $n$ defines a map of projective lines with
one point of index $n$ above infinity. Conversely, if a fiber of a
map of projective lines consists of a single point, put that point
and its image at infinity. The resulting rational function has no
finite pole, so its denominator is constant. We will use this
criterion on intermediate curves of genus zero.

\subsection{The different}
For a separable map $\pi\colon Z\to B$ of degree $d$, let $u$ and $z$
be local parameters at $b\in B$ and $P\in\pi^{-1}(b)$. Expand $u$
as a power series in $z$. The first exponent is the ramification
index $e_P$ and the order of $du/dz$ is the different exponent $d_P$.
When $p\nmid e_P$ the leading term survives differentiation and
$d_P=e_P-1$. When $p\mid e_P$ it disappears and $d_P\ge e_P$.
This is the distinction between tame and wild ramification in the
Riemann--Hurwitz formula
\begin{equation}\label{eq:prelimRH}
 2g(Z)-2=d(2g(B)-2)+\sum_P d_P.
\end{equation}
For a separable polynomial of degree $n$ the sum is $2n-2$.

If $\pi$ is Galois, the stabilizer $I$ of $P$ is its inertia group,
since the residue field is algebraically closed. The lower
ramification groups measure how closely an automorphism agrees
with the identity at $P$. They are
\[
 I_i=\{\sigma\in I:v_P(\sigma(z)-z)\ge i+1\}\qquad(i\ge0).
\]
Here $I_0=I$, the wild inertia $I_1$ is its normal Sylow $p$-subgroup,
and $I/I_1$ is cyclic of order prime to $p$. Hilbert's formula gives
\[
                    d_P=\sum_{i\ge0}(|I_i|-1).
\]
For a subgroup $S$ of the Galois group the lower groups in $Z\to Z/S$
are $I_i\cap S$, directly from the definition. In passing to a
quotient of the Galois group, the numbering compatible with images
is the upper numbering of Herbrand \cite[Ch.~IV]{Serre}.

\subsection{First cohomology and the genus}
The first rational cohomology of a compact Riemann surface of genus
$g$ has dimension $2g$. In characteristic $p$ the analogous space for
a curve $Z$ is $H^1_{\mathrm{\acute et}}(Z,\bQ)$, where $\ell$ is a
prime different from $p$. One can describe this representation in
terms of divisor classes. The Jacobian $J(Z)$ parametrizes divisor
classes of degree zero. Its Tate module is
\[
 T_\ell J(Z)=\varprojlim_m J(Z)[\ell^m](F),
\]
with transition maps given by multiplication by $\ell$. The
$\ell^m$-torsion is free of rank $2g(Z)$ over
$\mathbb Z/\ell^m\mathbb Z$. Tensoring the limit with $\bQ$ and
taking the dual gives the first cohomology of $Z$. Its dimension is
therefore $2g(Z)$. Since the coefficients have characteristic zero,
Maschke's theorem applies to the action of every finite group of
automorphisms, including groups whose order is divisible by $p$.
Lemma~\ref{lem:coh} relates invariant subspaces to quotient genera.

\subsection{Orbits and invariant vectors}
If a group $B$ permutes a finite set $\Omega$, the vectors of the
permutation module $\bQ[\Omega]$ fixed by a subgroup $I$ have constant
coefficients along each $I$-orbit. Thus
\[
             \dim\bQ[\Omega]^I=|I\backslash\Omega|.
\]
A similar observation applies to an induced representation
$\Ind_S^B U$. Here a copy of the $S$-module $U$ sits over each coset
$gS$. An invariant vector on an $I$-orbit of cosets is determined
by its component over one representative $gS$. That component must
be fixed by the stabilizer of $gS$, which acts on the copy of $U$
through $S\cap g^{-1}Ig$. Conversely such a component extends by
transport to the entire orbit. This gives
\begin{equation}\label{eq:induced}
 \dim(\Ind_S^B U)^I
   =\sum_{g\in I\backslash B/S}\dim U^{S\cap g^{-1}Ig}.
\end{equation}
This is Mackey's formula followed by Frobenius reciprocity. For
$I=B$ the right side reduces to $\dim U^S$.

\section{Affine monodromy}\label{sec:setup}
\subsection{Arithmetic and geometric groups}
Let $f$ be separable, let $t=f(x)$ with $x$ transcendental and let
$\mathcal L$ be the splitting field of $f(X)-t$ over $k(t)$. Write
$k_c$ for the algebraic closure of $k$ in $\mathcal L$ and put
\[
 A=\Gal(\mathcal L/k(t)),\qquad G=\Gal(\mathcal L/k_c(t)).
\]
Restriction to constants identifies $A/G$ with the cyclic group
$\Gal(k_c/k)$. Both groups act transitively on the $n$ roots, since
even over $\kk$ the extension $\kk(x)/\kk(t)$ has degree $n$.

The action of $A$ is primitive precisely when $f$ is indecomposable
over $k$. Indeed, blocks containing $x$ correspond by Galois theory
to intermediate fields of $k(x)/k(t)$. Such a field is rational
by L\"uroth's theorem. Its unique point over $t=\infty$ is rational
because it lies below $x=\infty$. Choose a coordinate $y$ with a
simple pole there. Then $y$ is a polynomial in $x$ and $t$ a
polynomial in $y$. Thus a proper intermediate field gives a
nontrivial polynomial decomposition, and conversely.

Suppose now that $f$ is indecomposable and exceptional of degree
$n=p^r$. The monodromy theorem of Fried, Guralnick and Saxl \cite{FGS},
as stated in \cite[Theorem~1.1]{GRZ}, gives a normal elementary
abelian subgroup $V$ of $A$ of order $n$. Indeed, the other degrees
in that theorem are primes different from $p$ and $p^j(p^j-1)/2$
for $p\in\{2,3\}$ and odd $j>1$, each with a nontrivial prime-to-$p$
factor. The orbits of $V$ form an $A$-invariant partition. Faithfulness
and primitivity make $V$ transitive, hence regular by its order.
Taking $x$ as origin identifies the roots with $V$ and gives
\[
                   A=V\rtimes H,\qquad H\le\GL_r(p).
\]
A block containing zero is closed under translation by each of its
elements, hence is a subspace. Conversely, translates of an
$H$-invariant subspace form a system of blocks. Thus primitivity
is equivalent to irreducibility of $H$ on $V$.

The intersection $G\cap V$ is an $H$-invariant subspace. If it
were trivial, normality of both groups in $A$ would give
$[G,V]=1$. A permutation commuting with all translations is itself
a translation, determined by the image of zero. Hence $G\le V$,
forcing $G=1$ in contradiction to transitivity. We conclude that
$V\le G$ and
\begin{equation}\label{eq:affine}
 G=V\rtimes H_0,\qquad H_0=G\cap H\lhd H,\qquad H/H_0\cong A/G.
\end{equation}

\subsection{The quotient curves}
Let $C$ be the curve over $\kk$ with function field $\mathcal L\kk$.
The three intermediate curves of interest are
\begin{equation}\label{eq:curves}
 X=C/H_0\simeq\Pone,\qquad T=C/G\simeq\Pone,\qquad Y=C/V.
\end{equation}
The maps fit into the commutative diagram
\[
\begin{tikzcd}[row sep=1.6em,column sep=2em]
 & C\arrow[dl,swap,"H_0"]\arrow[dr,"V"] & \\
 X=C/H_0\arrow[dr,swap,"f"] & & Y=C/V\arrow[dl,"H_0"]\\
 & T=C/G.&
\end{tikzcd}
\]
The left side contains the original polynomial map $X\to T$. On the
right, $Y\to T$ is Galois with group $G/V=H_0$.

Fix a point of $C$ with inertia group $I$ above $b\in T$. The fiber
in $C$ is the transitive $G$-set $G/I$. For $S\le G$ the points
of $C/S$ over $b$ are thus parametrized by $S\backslash G/I$ or,
by inversion, by $I\backslash G/S$. At the point of $C$ represented
by $g^{-1}I$ the inertia in $C\to C/S$ is $S\cap g^{-1}Ig$.
In particular, total ramification in $C/S\to T$ means that $I$
is transitive on $G/S$.

\subsection{The exceptional coset}
For a separable polynomial over a finite field, exceptionality is
equivalent to the diagonal being the only common orbit of $A$ and
$G$ on ordered pairs of roots \cite[p.~1361]{GRZ},
\cite[Lemma~4.1]{GTZ}. In the affine action, translating the first
coordinate to zero identifies these orbits with the $H$- and
$H_0$-orbits on difference vectors.

Choose $\alpha\in H$ mapping to a generator of $H/H_0$. An
$H_0$-orbit on nonzero vectors is an $H$-orbit precisely when it
is stable under $\alpha$. This happens if and only if
$\alpha v=h v$ for some $v\ne0$ and $h\in H_0$. Since
$H_0\alpha=\alpha H_0$, exceptionality is equivalent to
\begin{equation}\label{eq:ef}
           \Fix_V(\alpha h)=\{0\}\qquad(h\in H_0).
\end{equation}
On the dual $V^*=\operatorname{Hom}_{\F_p}(V,\F_p)$ the action is
$h\chi=\chi\circ h^{-1}$. A matrix and its inverse transpose have
fixed spaces of equal dimension. Thus \eqref{eq:ef} can equivalently
be tested on $V^*$.

\section{Polynomial covers from orbits on the dual}\label{sec:dop}
We first use the geometry of the two projective lines $X$ and $T$.
The following result applies over any algebraically closed field of
characteristic $p$.

\begin{theorem}[Dual orbits]\label{thm:dual}
Let a separable polynomial have geometric monodromy
$G=V\rtimes H_0$ acting on $G/H_0$ with regular translation subgroup
$V\simeq\F_p^r$. Use the curves in \eqref{eq:curves}.
For $0\ne\chi\in V^*$ put

\begin{equation}\label{eq:subgroups}
 K=\operatorname{Stab}_{H_0}(\chi),\qquad N_\chi=\ker\chi,
 \qquad E_\chi=V\rtimes K,\qquad L_\chi=N_\chi\rtimes K.
\end{equation}
Then the two quotient curves
\[
 Z=C/E_\chi=Y/K,\qquad Z'=C/L_\chi
\]
have genus zero. In coordinates with poles above $t=\infty$, the maps
$Z'\to Z\to T$ are polynomials, and the first is $u\mapsto u^p-u$.

If $I$ is inertia at infinity in $G$ and $J=IV/V\le H_0$, then $J$ and $H_0$
have exactly the same orbits on $V^*$.
\end{theorem}

\subsection{The intermediate cyclic cover}
For $(v,k)\in E_\chi$, define $\eta(v,k)=\chi(v)\in\F_p$. This is a homomorphism
into the additive group of $\F_p$, because
\[
 \chi(v+k w)=\chi(v)+\chi(w)\quad(k\in K).
\]
It is onto, and its kernel is $L_\chi$. Hence $L_\chi\lhd E_\chi$ and
$E_\chi/L_\chi\cong C_p$. The relevant tower is
\[
 C\longrightarrow Z'=C/L_\chi
   \xrightarrow{\ \ p\ \ } Z=C/E_\chi
   \xrightarrow{\ [H_0:K]\ } T=C/G.
\]
The degree of $Z\to T$ is the length of the orbit $H_0\chi$.
Indeed, projection onto $H_0$ identifies the $G$-set $G/E_\chi$ with
$H_0/K$, and $hK\mapsto h\chi$ identifies the latter with the orbit.
This description will also give the fiber of $Z\to T$ above infinity.

\subsection{The two intermediate genera are equal}
\begin{lemma}[Cohomology of quotient curves]\label{lem:coh}
Let $C$ be a smooth projective curve over an algebraically closed field of
characteristic $p$, let $S$ be a finite group of automorphisms, and take
$\ell\ne p$. Then
\begin{equation}\label{eq:quotcoh}
 \dim H^1_{\mathrm{\acute et}}(C,\bQ)^S=2g(C/S).
\end{equation}
\end{lemma}
\begin{proof}
Let $\pi:C\to C/S$. On the Jacobians, pullback of divisor classes and
pushforward (norm) of divisor classes satisfy
\[
 \pi_*\pi^*=[|S|],\qquad \pi^*\pi_*=\sum_{s\in S}s.
\]
The pullback of the image of a point consists of its $S$-orbit,
each point counted with multiplicity equal to the order of its
stabilizer. This proves the second identity on divisors. The first
follows by summing the ramification indices in a fiber.
On rational Tate modules the first identity makes $\pi^*$ injective.
The second shows that every invariant vector $w$ is in its image,
since $w=\pi^*\pi_*w/|S|$. Hence the invariant space has dimension
$2g(C/S)$. Dualizing preserves the multiplicity of the trivial
representation in characteristic zero, giving \eqref{eq:quotcoh}.
See also \cite[Theorem~3.1]{DD}.
\end{proof}

Set $M=H^1_{\mathrm{\acute et}}(C,\bQ)$, with the left group action given by
inverse pullback. Fix a primitive $p$-th root of unity $\xi\in\bQ$. We regard an
additive functional $\psi\in V^*$ as the multiplicative character
\[
                 v\longmapsto \xi^{\psi(v)}.
\]
The exponent is interpreted in $\mathbb Z/p\mathbb Z$. The finite abelian group
$V$ acts semisimply on $M$ because the coefficient field has characteristic
zero. Thus
\begin{equation}\label{eq:charspaces}
 M=\bigoplus_{\psi\in V^*} M_\psi,
 \qquad M_\psi=\{w\in M:v w=\xi^{\psi(v)}w\text{ for every }v\in V\}.
\end{equation}
For $h\in H_0$ we have $hM_\psi=M_{h\psi}$. Indeed, for $m\in M_\psi$
the equality $v(hm)=h((h^{-1}vh)m)=\xi^{\psi(h^{-1}v)}hm$ gives
the required character. Grouping the summands into orbits yields
\[
 \bigoplus_{\psi\in H_0\chi}M_\psi\cong\Ind_K^{H_0}M_\chi.
\]
Here the copy of $M_\chi$ indexed by $hK$ maps onto $hM_\chi$.

Since $C/H_0=X\simeq\Pone$, Lemma~\ref{lem:coh} implies $M^{H_0}=0$. Each
orbit-sum therefore has no $H_0$-invariants. Frobenius reciprocity gives
\begin{equation}\label{eq:novinvariants}
 (M_\chi)^K=0.
\end{equation}
Every nonzero multiple $a\chi$ has the same stabilizer $K$,
so $(M_{a\chi})^K=0$ for $a\in\F_p^\times$.

The characters trivial on $N_\chi$ are precisely those which
factor through the one-dimensional quotient $V/N_\chi$. Thus
\[
 M^{N_\chi}=M_0\oplus\bigoplus_{a\in\F_p^\times} M_{a\chi}.
\]
Since $K$ fixes each of these characters, taking $K$-invariants and using
\eqref{eq:novinvariants} yields
\begin{equation}\label{eq:equalinvariants}
 M^{L_\chi}=(M^{N_\chi})^K=M_0^K=(M^V)^K=M^{E_\chi}.
\end{equation}
By Lemma~\ref{lem:coh}, $g(Z')=g(Z)$. Writing $g_0$ for their
common genus and $\Diff(Z'/Z)$ for the degree of the different, we
obtain
\begin{equation}\label{eq:dopRH}
 2g_0-2=p(2g_0-2)+\Diff(Z'/Z).
\end{equation}
In particular $g_0\le1$, with equality precisely when $Z'\to Z$
is unramified. To distinguish the two possibilities we examine
the points at infinity.

\subsection{Fourier decomposition and total ramification}
Let $\mathcal P=\bQ[G/H_0]\cong\bQ[V]$ be the permutation module on the roots.
Write $[v]$ for its basis vectors. For $\psi\in V^*$ define
\[
                e_\psi=\sum_{v\in V}\xi^{-\psi(v)}[v].
\]
Character orthogonality shows that the $e_\psi$ form a basis.
Changing the summation variable from $v$ to $v+w$ shows that a
translation $w$ acts on $e_\psi$ by $\xi^{\psi(w)}$. Changing it to
$hv$ gives $h e_\psi=e_{h\psi}$ for $h\in H_0$. Hence
\begin{equation}\label{eq:fourier}
 \mathcal P=\bQ e_0\oplus
    \bigoplus_{O\subset V^*\setminus\{0\}}\mathcal P_O,
 \qquad \mathcal P_O=\langle e_\psi:\psi\in O\rangle,
\end{equation}
where the sum runs over $H_0$-orbits. On $E_\chi$, the line $\bQ e_\chi$ has character
\[
             \theta_\chi(v,k)=\xi^{\chi(v)},
 \qquad \ker\theta_\chi=L_\chi.
\]
The translates of this line give the induced representation
\begin{equation}\label{eq:indchar}
             \mathcal P_{H_0\chi}\cong\Ind_{E_\chi}^G\theta_\chi.
\end{equation}

Let $I\le G$ be the inertia at a fixed point above infinity. Total ramification
of $X\to T$ means exactly that $I$ is transitive on $G/H_0$. The $I$-invariants
of a permutation representation consist of the vectors constant on its orbits.
Therefore $\dim\mathcal P^I=1$. Since the first summand of \eqref{eq:fourier} is
already a trivial one-dimensional representation, all the nonzero orbit-summands
satisfy $\mathcal P_O^I=0$.

Apply \eqref{eq:induced} to \eqref{eq:indchar}, with
${\bQ}_{\theta_\chi}$ denoting the character line. This gives
\begin{equation}\label{eq:mackey}
 0=\dim\mathcal P_{H_0\chi}^I
  =\sum_{g\in I\backslash G/E_\chi}
       \dim({\bQ}_{\theta_\chi})^{E_\chi\cap g^{-1}Ig}.
\end{equation}
To interpret a summand, follow a coefficient of a fixed vector
around one $I$-orbit of the lines $\bQ e_\psi$. Transport determines
all coefficients from the first one. That coefficient can be nonzero
exactly when its line stabilizer acts trivially on the line.
Each summand in \eqref{eq:mackey} is therefore zero or one.
Since their sum is zero, for every $g$ the group
$E_\chi\cap g^{-1}Ig$ has nontrivial image in
$E_\chi/L_\chi$.

This image is the inertia group of $Z'\to Z$ at the point
corresponding to $IgE_\chi$. Thus \emph{every} point of $Z$ above
$t=\infty$ ramifies in $Z'$. Equation~\eqref{eq:dopRH} now gives
\begin{equation}\label{eq:dopgenus}
                          g(Z')=g(Z)=0.
\end{equation}

\subsection{The unique point above infinity}
Over $\kk$ both curves in \eqref{eq:dopgenus} are projective lines.
An element of order $p$ in $\PGL_2(\kk)$ has a single Jordan block
after scaling a matrix representative. In a suitable coordinate $u$
on $Z'$ a generator therefore acts by $u\mapsto u+1$. The function
$u^p-u$ is invariant and has degree $p$, so it generates the fixed
field. The only ramified point is the pole of $u$, with lower jump
one.

By \eqref{eq:mackey} every point of $Z$ over $t=\infty$ ramifies
in $Z'$. As $Z'\to Z$ has just one branch point, this fiber of
$Z\to T$ consists of a single point. In the coordinate $u^p-u$ on $Z$, the function $t$ has just
one pole, at infinity, and hence is a polynomial.

The points in this fiber also parametrize the $I$-orbits on $G/E_\chi$.
Under the identification with $H_0\chi$ the action factors through
$J=IV/V$. Thus $J$ acts transitively on $H_0\chi$ for every nonzero
$\chi$. Both groups fix zero. This proves Theorem~\ref{thm:dual}.
\hfill\(\square\)

\begin{corollary}\label{cor:regularorbit}
Every nonzero $H_0$-orbit length on $V^*$ divides $|J|$. If $J=Q_w\rtimes C_e$
with $Q_w$ a $p$-group, the least common multiple of the prime-to-$p$ parts of
these orbit lengths divides $e$. If $H_0$ has a regular orbit on $V^*$, then $Y$
is rational and $J=H_0$.
\end{corollary}
\begin{proof}
Theorem~\ref{thm:dual} identifies each orbit with a $J$-orbit,
giving the divisibilities. A regular $H_0$-orbit has $|H_0|$ elements,
so transitivity forces $J=H_0$. In this case $K=1$, and
$Y=Z$ is rational by \eqref{eq:dopgenus}.
\end{proof}

\section{From inertia to multiplicative cosets}\label{sec:cyclo}
\subsection{Frobenius at infinity}
Return to the finite field $k$. Fix a place of $\mathcal L$
above $t=\infty$ and let $\mathcal D\le A$ be its decomposition group. Its
residue field $\kappa$ is a finite extension of $k$ containing the constant
field $k_c$. The exact local decomposition--inertia sequence has quotient
$\Gal(\kappa/k)$ because the base point $\infty$ is $k$-rational. Restricting
residue-field automorphisms to $k_c$ is onto $\Gal(k_c/k)$, since both are
finite fields. Thus the projection $\mathcal D\to A/G$ is onto. Choose
$\sigma\in\mathcal D$ inducing $q_0$-power Frobenius on $k_c$.

The inertia $I$ of this place is contained in $G$, since constants embed in the
residue field. It is normal in $\mathcal D$. Upon passing to $\kk$ it is, up to
the corresponding choice of geometric point, exactly the geometric inertia used
in Theorem~\ref{thm:dual}. Let $\alpha$ be the image of $\sigma$ under the
homomorphism $A=V\rtimes H\to H$. Then $\alpha$ normalizes the same $J=IV/V$,
and its image generates $H/H_0$. In particular,
\begin{equation}\label{eq:alpha}
               H=\langle H_0,\alpha\rangle,\qquad \alpha J\alpha^{-1}=J.
\end{equation}
Projection to $A/V$ removes the translation part of $\sigma$.
It preserves the action on $k_c$, since $V\le G$.

\begin{lemma}[Tame projected inertia]\label{lem:tame}
The inertia group $J$ in $Y\to T$ at infinity is cyclic of order
prime to $p$. Each nonidentity element of $J$ fixes only zero in $V^*$.
\end{lemma}
\begin{proof}
Let $Q_w$ be the wild inertia subgroup of $J$ and put
$U_0=(V^*)^{Q_w}$. Each $Q_w$-orbit of length greater than one has
length divisible by $p$. Thus $|U_0|\equiv |V^*|\equiv0\pmod p$.
Since $0\in U_0$, the space $U_0$ contains a nonzero vector.

Because $Q_w\lhd J$, the subspace $U_0$ is $J$-stable. By
Theorem~\ref{thm:dual}, any $J$-invariant subset of $V^*$ is a union of
$H_0$-orbits. Thus $U_0$ is $H_0$-invariant. By \eqref{eq:alpha}, $\alpha$
normalizes $Q_w$, which is the unique Sylow $p$-subgroup of $J$. Hence it
preserves $U_0$. It follows that $U_0$ is $H$-invariant. The irreducibility of
$H$ on $V^*$ forces $U_0=V^*$, so the faithful action gives $Q_w=1$.

Thus $J$ is tame cyclic. The group $B=\langle J,\alpha\rangle$
acts irreducibly on $V^*$, since every $J$-stable subspace is
$H_0$-stable by orbit equality. For $1\ne j\in J$ the subgroup
$\langle j\rangle$ is characteristic in $J$ and hence normal in $B$.
Its fixed space is a proper $B$-stable subspace by faithfulness,
so it is zero.
\end{proof}
Thus $J$ acts freely on the nonzero vectors of $V^*$ and, by
duality, also on those of $V$. All the nonzero $H_0$-orbits on $V^*$
have the same length $e=|J|$.

\begin{example}\label{ex:sl3}
Return to the action of $H_0=\operatorname{SL}_3(2)$ on $\F_{16}^3$
from the introduction. Use the pairing
$(u,v)\mapsto\Tr_{\F_{16}/\F_2}(\sum_i u_i v_i)$ to identify the dual
with triples over $\F_{16}$. The inverse transposes run through
$\operatorname{GL}_3(2)=\operatorname{SL}_3(2)$. The orbit of
$(1,0,0)$ has length seven. For $\lambda\in\F_{16}\setminus\F_2$,
the images of $(1,\lambda,0)$ are $u+\lambda v$ with $u,v$ independent
over $\F_2$ in $\F_2^3$. Distinct pairs give distinct images, so this
orbit has length $7\cdot6=42$. The unequal lengths exclude this group
action from polynomial monodromy under our hypotheses.
\end{example}

\subsection{Cyclotomy and the McConnel--Lenstra theorem}
\begin{proposition}\label{prop:cyclotomy}
For an exceptional polynomial under consideration, either $H_0=J$ is cyclic, or
$J$ is irreducible on $V^*$ and there is an identification $V^*=\F_n$ in which
\begin{equation}\label{eq:semilin}
 J=D<\F_n^\times,\qquad
 H_0=D\rtimes D_0\le\F_n^\times\rtimes\Gal(\F_n/\F_p).
\end{equation}
Here $D$ is a proper multiplicative subgroup, $D_0$ is cyclic, and every element
of $D_0$ induces the identity on $\F_n^\times/D$.
\end{proposition}
\begin{proof}
If $J=1$, orbit equality and faithfulness give $H_0=1$. Suppose $J\ne1$ is
reducible on $V^*$. By Maschke's theorem, since $p\nmid|J|$, there is a
$J$-invariant decomposition $V^*=U_1\oplus U_2$ into two nonzero subspaces. Both
are $H_0$-invariant by Theorem~\ref{thm:dual}. For a fixed $h\in H_0$ and
nonzero $u_i\in U_i$, write
\[
 hu_1=j_1u_1,\qquad hu_2=j_2u_2,\qquad h(u_1+u_2)=j_3(u_1+u_2),
\]
where $j_i\in J$, using orbit equality each time. Comparing the two coordinates
gives $j_1u_1=j_3u_1$ and $j_2u_2=j_3u_2$. Freeness on nonzero vectors gives
$j_1=j_2=j_3$. Fixing $u_2$ while varying $u_1$, and then reversing the roles,
shows that one element of $J$ agrees with $h$ on both subspaces and hence
everywhere. Therefore $H_0=J$.

Suppose now that $J$ is irreducible. A generator has irreducible
minimal polynomial of degree $r$ over $\F_p$. Hence $\F_p[J]$ is a
field of order $n$ and $V^*$ is one-dimensional over it. Identify
$V^*$ with $\F_n$ so that $J$ acts by multiplication by a subgroup
$D$ of $\F_n^\times$. If $D=\F_n^\times$, the nonzero vectors form
a single $H_0$-orbit. This orbit is stable under $\alpha$, contrary
to \eqref{eq:ef}. Thus $D$ is proper.

For every $h\in H_0$, the orbit equality states that $h(x)D=xD$ for every
$x\in\F_n^\times$. Let $\phi:\F_n^\times\to\F_n^\times/D$ be the quotient
homomorphism, whose target is nontrivial. By the additivity of $h$ we obtain,
for $x\ne y$,
\begin{equation}\label{eq:diffcosets}
 \phi(h(x)-h(y))=\phi(h(x-y))=\phi(x-y).
\end{equation}

McConnel's theorem \cite{McConnel}, in the form of
\cite[Theorem~1]{Lenstra}, says that a permutation of a finite
field preserving the values of a nontrivial multiplicative quotient
on all differences is $x\mapsto a\tau(x)+b$, where
$a\in\ker\phi$ and $\tau$ is a field automorphism with $\phi\tau=\phi$.
By \eqref{eq:diffcosets} this applies to $h$, and $h(0)=0$ gives
$b=0$. Multiplication by $a^{-1}$ belongs to $D\le H_0$, so
$\tau\in H_0$. Taking $D_0=H_0\cap\Gal(\F_n/\F_p)$ gives
\eqref{eq:semilin}.
\end{proof}

We will also use \eqref{eq:semilin} to count orbits on $V$.
For each group element the number of fixed vectors on $V$ and on $V^*$
is the same. Averaging over any subgroup shows that its orbit counts
on the two spaces agree.

\section{Ramification and the genus of the translation quotient}\label{sec:endgame}
\subsection{The different of the polynomial map}
We will determine the genus of $Y$ by bounding the finite ramification
of $X\to T$. Both covers can be studied using the inertia groups of
$C\to T$.

For a branch value $b\in T$ let $I_b$ be inertia at a chosen
point of $C$ above $b$, with lower ramification groups $I_{b,i}$.
Write $o(R)$ for the number of orbits of $R\le G$ on the affine root
set $V$, and $D_b$ for the sum of the different exponents in $X$
above $b$. The permutation form of the conductor formula
\cite[Sec.~2]{GM} gives
\begin{equation}\label{eq:conductor}
 D_b=\sum_{i\ge0}\frac{|I_{b,i}|}{|I_b|}\bigl(n-o(I_{b,i})\bigr).
\end{equation}
To derive this equality, take one $I_b$-orbit with representative
$gH_0$ and stabilizer $S=I_b\cap gH_0g^{-1}$. Write $L/K$ for the
completed Galois extension at our chosen point. The point of $X$
corresponding to this orbit has local extension $L^S/K$.
In the tower $L/L^S/K$, transitivity of the different and
Hilbert's formula give
\begin{align*}
 d(L^S/K)
  &=\frac{d(L/K)-d(L/L^S)}{|S|}\\
  &=\sum_{i\ge0}\frac{|I_{b,i}|-|S\cap I_{b,i}|}{|S|}\\
  &=\sum_{i\ge0}\frac{|I_{b,i}|}{|I_b|}
             \bigl([I_b:S]-[I_b:I_{b,i}S]\bigr).
\end{align*}
Since $I_{b,i}$ is normal in $I_b$, its orbits on $I_b/S$ are
indexed by $I_b/I_{b,i}S$. Summing the last line over all $I_b$-orbits
proves \eqref{eq:conductor}.

Riemann--Hurwitz gives $\sum_b D_b=2n-2$. At infinity let
$I=I_{\infty,0}$ and $P=I_{\infty,1}$. Transitivity of $I$ implies
that the $P$-orbits have equal size and that $I/P$ permutes them
transitively. Their number divides both $n$ and the prime-to-$p$
integer $|I/P|$, so $P$ is transitive. By Lemma~\ref{lem:tame}
the image of $I$ in $G/V$ is tame. Hence $P\le V$, and
transitivity forces $P=V$. We have proved
\begin{equation}\label{eq:inertia-above}
 I_{\infty,0}=V\rtimes J,\qquad I_{\infty,1}=V,\qquad |I_{\infty,0}|=ne.
\end{equation}

Let $W$ denote the wild contribution at infinity, given by
\[
                         W=D_\infty-(n-1).
\]
The terms for $i=0,1$ in \eqref{eq:conductor} are $n-1$ and
$(n-1)/e$, respectively. All later terms are nonnegative. Hence
\begin{equation}\label{eq:wildsum}
 W+\sum_{b\ne\infty} D_b=n-1,\qquad
                  W\ge\frac{n-1}{e}>0.
\end{equation}

\subsection{Fixed points of finite inertia}
\begin{lemma}\label{lem:finitefix}
For every finite branch value $b$, the inertia $I_b$ has a common fixed point on
the affine root set. After conjugating by a translation, $I_b\le H_0$. In
particular $I_b\cap V=1$, and the completed local extensions of $C\to T$ and
$Y\to T$ at the corresponding points agree.
\end{lemma}
\begin{proof}
Write $I_b=P\rtimes C_d$, where $P$ is its wild subgroup and
$p\nmid d$. If $P$ had no common fixed point, every $P$-orbit would
have length divisible by $p$. The same would hold for every
$I_b$-orbit. These lengths are the ramification indices on $X$ above
$b$, so every point in that fiber would be wildly ramified. Summing
$d_P\ge e_P$ over the fiber would give $D_b\ge n$, contrary to
\eqref{eq:wildsum}.

The fixed set of $P$ is therefore a nonempty affine subspace.
Normality of $P$ makes it stable under $C_d$. Averaging any orbit
in it under $C_d$ gives a point of the same subspace fixed by $C_d$,
since $d$ is invertible in $\F_p$. Translate this point to zero to
obtain $I_b\le H_0$.

The inertia in $C\to Y$ is $I_b\cap V=1$, since a translation fixing
a point is trivial. The residue field is algebraically closed, so
$C\to Y$ has local degree one above $b$. This identifies the two
completed extensions over $T$.
\end{proof}

\subsection{Semilinear groups and their wild inertia}
If $H_0=J$, Lemma~\ref{lem:tame} and Corollary~\ref{cor:regularorbit}
give $g(Y)=0$. We now treat the other case in
Proposition~\ref{prop:cyclotomy}, where $H_0=D\rtimes D_0$.
We first record two facts about semilinear transformations.
The field automorphism in $x\mapsto a x^{p^i}$ on $\F_n$ has order
$c=r/\gcd(i,r)$. If the map fixes a nonzero vector $x_0$, its full
fixed space is
\[
                         x_0\F_{p^{r/c}}.
\]
This follows by dividing the fixed-point equation for $x$ by that for $x_0$.
Otherwise its fixed set consists only of zero. A nonidentity scalar fixes only
zero. In particular a map with nontrivial field part fixes at most $p^{r/2}$
vectors. If its field part has nontrivial $p$-power order, the sharper bound
$p^{r/p}$ holds. These fixed-vector counts also hold on the dual of this
representation.

Every $p$-subgroup $P$ of
$\Gamma L_1(n)=\F_n^\times\rtimes\Gal(\F_n/\F_p)$ injects into the
field automorphism group, hence is cyclic. Each element normalizing
$P$ centralizes it. Indeed, conjugation preserves the projection to
the abelian field automorphism group, and this projection is
injective on $P$.

\begin{lemma}[Finite wild branch points]\label{lem:wild}
In the noncyclic semilinear case of Proposition~\ref{prop:cyclotomy}, there are
no finite wild branch points if $p$ is odd. If $p=2$ and there is such a point,
it is the unique finite branch point, and its inertia and lower ramification
groups are
\[
                 I_0=I_1=C_2,\qquad I_2=1.
\]
\end{lemma}
\begin{proof}
By Lemma~\ref{lem:finitefix} a finite wild inertia is contained, after
translation, in $H_0$. Write it as $I_b=P\rtimes C_d$, with $s=|P|>1$. The
normalizer observation shows that $I_b=P\times C_d$. Let $\kappa\ge1$ be the
first lower jump, so $I_{b,1}=\cdots=I_{b,\kappa}=P$ and $I_{b,\kappa+1}<P$.

Let $\zeta$ be the tangent multiplier of a tame generator, a
primitive $d$-th root of unity. In a local parameter $s$, an element
at the first jump has expansion
$s\mapsto s+c s^{\kappa+1}+\cdots$. Conjugating by the tame generator
multiplies $c$ by $\zeta^\kappa$ or its inverse according to the
convention for the action \cite[Ch.~IV, Sec.~2]{Serre}. Some $c$ is
nonzero, and the tame generator centralizes $P$. Hence
$\zeta^\kappa=1$, so $d\mid\kappa$.

In \eqref{eq:conductor} the term for $i=0$ is at least $n-o(P)$,
and the next $\kappa$ terms sum to $\kappa(n-o(P))/d$. Consequently
\begin{equation}\label{eq:wildlower}
                            D_b\ge 2(n-o(P)).
\end{equation}
Every nonidentity element of $P$ has nontrivial $p$-power field part. Put
$u=p^{r/p}$, which is an integer because $p\mid r$. Burnside's orbit formula,
using the fixed-point bound above, yields
\begin{equation}\label{eq:wildbound}
 o(P)\le\frac{n+(s-1)u}{s},\qquad
                 D_b\ge\frac{2(s-1)}s(n-u).
\end{equation}

If $p\ge3$, then $s\ge p\ge3$, $u\ge p$, and $n=u^p$. Therefore
\[
 D_b\ge\tfrac43(n-u)>n-1.
\]
The strict inequality follows from $n-4u+3>0$ for $u\ge3$ and $n\ge u^3$. This
contradicts \eqref{eq:wildsum}. If $p=2$ and $s\ge4$, then $4\mid r$, $u=\sqrt
n\ge4$, and
\[
 \tfrac32(n-u)-(n-1)=\frac{(u-1)(u-2)}2>0.
\]
This again contradicts \eqref{eq:wildsum}. Thus $p=s=2$.

Now $D_b\ge n-u$, where $u=\sqrt n\ge2$. By
Lemma~\ref{lem:finitefix} and the fixed-space bound, each nonidentity
element of any other finite inertia fixes at most $u$ vectors. Burnside's
formula makes the contribution of that inertia at least $(n-u)/2$.
The two contributions would sum to at least $3(n-u)/2\ge n-1$,
contradicting $W>0$ in \eqref{eq:wildsum}. Hence $b$ is the only
finite branch point.

Consider the cyclic cover $Y/D\to T$ with group $H_0/D$.
It is unramified at infinity because $J=D$, so it can ramify only
at $b$. Any nontrivial odd-order quotient would give a tame Galois
cover of degree $m>1$ ramified at most at one point. The right side
of Riemann--Hurwitz would then be at most $-2m+(m-1)<-2$.
Thus $H_0/D$ is a $2$-group, and the odd-order subgroup $C_d$
lies in the scalar group $D$.

The involution in $P$ acts on $\F_{u^2}$ by $x\mapsto a x^u$
with $a^{u+1}=1$. Since the image of $x\mapsto x^{u-1}$ on
$\F_{u^2}^\times$ is the group of order $u+1$, there is a nonzero
fixed point. Thus the involution fixes exactly $u$ vectors.
A nonidentity scalar fixes only zero. Its product with the commuting
involution also fixes only zero, since the square of this product
is a nonidentity scalar.
Burnside's formula now gives
\begin{equation}\label{eq:exactorbits}
                   o(I_b)=\frac{n+u+2d-2}{2d}.
\end{equation}
Using the tame term and at least the first $d$ wild levels in
\eqref{eq:conductor}, we now have
\[
 D_b\ge n-o(I_b)+n-o(P)=\frac{3n-u}{2}-o(I_b).
\]
Since $n=u^2$, substitution of \eqref{eq:exactorbits} gives
\begin{equation}\label{eq:dineq}
 D_b-(n-1)\ge\frac{(u-1)((d-1)u-2)}{2d}.
\end{equation}
For $d\ge3$ the right side is positive, contrary to
\eqref{eq:wildsum}. Since $d$ is odd, $d=1$ and $I_b=C_2$.
If the lower jump were at least two, the first three terms of
\eqref{eq:conductor} would already give
$D_b\ge3(n-u)/2\ge n-1$. Thus the jump is one.
\end{proof}

\subsection{Finite tame ramification}
\begin{lemma}\label{lem:tamebranch}
In the noncyclic case, if all finite branch points are tame, there
are at most two. If there are two, $p$ is odd and both inertia
groups have order two.
\end{lemma}
\begin{proof}
We prove the tame bound of \cite[Lemma~2.1]{GM} here using
\eqref{eq:semilin}. For a finite inertia group $I_b$ of order $d>1$,
Lemma~\ref{lem:finitefix} lets us regard $I_b$ as a subgroup of
$H_0$. In characteristic two a nonidentity element of odd order
has a fixed space of codimension at least two. Otherwise an
invariant one-dimensional complement would carry a nontrivial
scalar in $\F_2^\times$. Thus $d\ge3$ and Burnside's formula gives
\[
 D_b=n-o(I_b)\ge(1-1/d)(n-n/4)\ge n/2.
\]
By \eqref{eq:wildsum} there is at most one such point.

Suppose $p$ is odd and put $u=\sqrt n$. Since $D_0$ is nontrivial,
$r\ge2$ and $u\ge3$. Each nonidentity element fixes at most $u$
vectors, so
\[
       D_b\ge(1-1/d)(n-u)\ge(n-u)/2.
\]
Three points would contribute at least $3(n-u)/2\ge n-1$.
Suppose there are two. The nontrivial cyclic cover $Y/D\to T$
is unramified at infinity and tame everywhere. Its inertia at each
of the two finite branch values must be the full group $H_0/D$.
Indeed, quotienting by either inertia would otherwise give a
nontrivial tame Galois cover of a projective line branched at most
at one point, which Riemann--Hurwitz excludes.

Let $c=|H_0/D|$. Both finite inertia orders are divisible by $c$.
If $c\ge3$, the two contributions sum to at least
$4(n-u)/3\ge n-1$ since $u\ge3$. Thus $c=2$. In an inertia group
of order $d$, exactly $d/2$ elements are scalars, and each
nonidentity scalar fixes only zero. Averaging the fixed-point
counts gives the sharper bound
\[
 D_b\ge \tfrac12(n-u)+\bigl(\tfrac12-1/d\bigr)(n-1).
\]
If either order is at least four, the sum is at least
\[
 (n-u)+(n-1)/4=(n-1)+(u-1)(u-3)/4\ge n-1.
\]
This contradicts \eqref{eq:wildsum}. Both orders are therefore two.
\end{proof}

\subsection{Riemann--Hurwitz for the translation quotient}
\begin{theorem}\label{thm:genus}
Let $f$ be separable, indecomposable over $k$ and exceptional of
degree $p^r$. Then $g(C/V)=0$.
\end{theorem}
\begin{proof}
If $H_0=J$ this follows from Corollary~\ref{cor:regularorbit} and
Lemma~\ref{lem:tame}. Otherwise, set $h=|H_0|$ and write $J_b$ for
inertia in $Y\to T$, with lower groups $J_{b,i}$. Riemann--Hurwitz
for this Galois cover gives
\[
 2g(Y)-2=-2h+\sum_b \frac{h}{|J_b|}\sum_{i\ge0}(|J_{b,i}|-1).
\]
At infinity the contribution is $h(1-1/e)$ by
Lemma~\ref{lem:tame}. At finite points Lemma~\ref{lem:finitefix}
identifies the local extensions with those in $C\to T$. In the
wild case of Lemma~\ref{lem:wild}, the filtration $C_2,C_2,1$
gives a contribution of $h$. Together with Lemma~\ref{lem:tamebranch}
this gives the following possibilities.
\[
\begin{array}{c|c}
\text{finite ramification}&2g(Y)-2\\ \hline
\text{none}&-h(1+1/e)\\
\text{one tame point of order }d&-h(1/d+1/e)\\
\text{two tame points of order }2&-h/e\\
 \text{one wild point of order }2\text{ and jump }1&-h/e
\end{array}
\]
Every expression is strictly negative. Thus $g(Y)=0$.
\end{proof}

\section{Additive and subadditive polynomials}\label{sec:cyclic}
\subsection{The cyclic stabilizer}
Suppose $H_0$ is cyclic of order $d$. Each subgroup is characteristic
in $H_0$ and hence normal in $H$. The fixed space of any nontrivial
subgroup on $V^*$ is therefore $H$-stable and proper, hence zero.
Consequently every nonzero orbit has size $d$. By
Theorem~\ref{thm:dual} we have $J=H_0$, so $p\nmid d$ and $d\mid n-1$.

For $d>1$, the cyclic group acts on $Y\simeq\Pone$ as a conjugate of the
multiplication group of $d$-th roots of unity. It has exactly two fixed points,
which give the two branch values of $Y\to T$, both with inertia $C_d$. One of
them lies over $t=\infty$, and the other gives the only finite branch value.
Lemma~\ref{lem:finitefix} transfers the finite tame inertia to the original
polynomial. It fixes one vector and acts freely on the rest, so its orbit count
is $1+(n-1)/d$, so its different contribution is $(n-1)(1-1/d)$.
Equation~\eqref{eq:wildsum} gives
\[
                        W=(n-1)/d.
\]
This is exactly the first wild term. Every nontrivial subgroup acts
faithfully on the root set and contributes a positive term to
\eqref{eq:conductor}. Therefore
\[
 I_{\infty,0}=V\rtimes H_0,\qquad I_{\infty,1}=V,\qquad I_{\infty,2}=1.
\]
Galois Riemann--Hurwitz for $C\to T$, of degree $nd$, then gives
\[
 2g(C)-2=-2nd+(nd-1)+(n-1)+n(d-1)=-2.
\]
For $d=1$, $C=X$ is already rational. Thus $g(C)=0$ in every cyclic case.

\subsection{Coordinates on the Galois closure}
Choose a coordinate $z$ on $C=\Pone$. The abelian $p$-group $V$
fixes a point, since it preserves the unique fixed point of any of
its nonidentity elements. Taking that point as infinity makes $V$ a
group of translations $z\mapsto z+w$ for a finite $\F_p$-subspace
$\calW\subset\kk$ of size $n$. Its normalizer preserves infinity.
For $d>1$, translate the unique finite fixed point of a generator
of $H_0$ to zero. The action of $H_0$ is then multiplication by
$\mu_d$.

The monic root polynomial
\[
                 L_{\calW}(Z)=\prod_{w\in\calW}(Z-w)
\]
is separable and additive. To see additivity directly, use induction on
$\dim_{\F_p}\calW$. If $\calW=\calW'\oplus\F_p w$, then
\[
 L_{\calW}(Z)=L_{\calW'}(Z)^p-L_{\calW'}(w)^{p-1}L_{\calW'}(Z),
\]
by the product formula over $\F_p$. The induction starts with
$L_{\{0\}}(Z)=Z$. Since $\mu_d$ stabilizes $\calW$ and
$d\mid n-1$, we have
\[
 L_{\calW}(\zeta z)=\zeta^n L_{\calW}(z)=\zeta L_{\calW}(z)
 \qquad(\zeta\in\mu_d).
\]
The invariant functions $z^d$ and $L_{\calW}(z)^d$ have degrees $d$
and $nd$, respectively, so they generate the fixed fields of
$H_0$ and $G$. Both have their sole pole at infinity. The changes
from the original source and target coordinates are therefore
affine, and the polynomial in the new coordinates satisfies
\[
                         S(Z^d)=L_{\calW}(Z)^d.
\]
For $d=1$ this is additive. Otherwise $L_{\calW}(Z)=Z R(Z^d)$ and $S(X)=X
R(X)^d$, since the $\mu_d$-equivariance forces every exponent of $L_{\calW}$ to
be congruent to one modulo $d$.

\subsection{Descent to the ground field}
When $d=1$, subtracting $f(0)$ gives an additive polynomial over $k$,
since additivity is preserved by scaling the input and output.
Dividing by the leading coefficient makes it monic.

For $d>1$ the unique finite branch value has exactly one simple
preimage. In the model $S(X)=X R(X)^d$ the two points are both zero.
Indeed, $R(0)\ne0$ by separability, and the nonzero roots of $S$
have multiplicity $d$ because $Z R(Z^d)$ is separable. Uniqueness
makes both distinguished points of the original cover fixed by
Frobenius. Translate them to zero over $k$ and scale the output
to obtain a monic polynomial $S_0$. Over $\kk$ the two normalized
models differ only by scalings, so for some $b\in\kk^\times$
\[
 S_0(X)=b^{-n}S(bX)=X R_0(X)^d,\qquad
 R_0(X)=b^{-(n-1)/d}R(bX).
\]
The polynomial $R_0$ is the unique monic $d$-th root of $S_0(X)/X$.
It is therefore fixed by Frobenius and belongs to $k[X]$. If
$\lambda^d=b$, then
\[
          Z R_0(Z^d)=\lambda^{-n} L_{\calW}(\lambda Z).
\]
The right side is additive and separable, giving \eqref{eq:cycform}
over the ground field.

\subsection{The test on the roots}
We now start from the coefficients of \eqref{eq:cycform}. The
following description recovers both monodromy groups from $L$.

\begin{proposition}\label{prop:cyctest}
Let $S=S_{d,L}$ be as in \eqref{eq:cycform}. Then $S$ is
indecomposable over $k$ if and only if $\langle\mu_d,\Phi\rangle$
acts irreducibly on $\calW_L$. It is exceptional if and only if
\eqref{eq:root-test} holds, or equivalently if and only if its
only root in $k$ is zero.
\end{proposition}
\begin{proof}
Take $z$ transcendental and put $t=L(z)^d$. The translations
$z\mapsto z+w$ for $w\in\calW_L$ and the rotations
$z\mapsto\zeta z$ for $\zeta\in\mu_d$ preserve $t$. They generate
a group of order $nd=[\kk(z):\kk(t)]$, so the extension is Galois.
The roots of $S(X)-t$ are
\[
                     x_w=(z+w)^d\qquad(w\in\calW_L).
\]
In fact $S(x_w)=L(z+w)^d=t$. Equality of two such functions would
give $z+w=\zeta(z+w')$ with $\zeta\in\mu_d$, hence
$\zeta=1$ and $w=w'$. On these labels a translation by $v$ acts
by $w\mapsto w+v$, and $z\mapsto\zeta z$ acts by
$w\mapsto\zeta^{-1}w$. The action is faithful. Thus $\kk(z)$ is
the geometric splitting field, with point stabilizer $\mu_d$.

Extend Frobenius on $\kk$ to $\kk(z)$ by fixing $z$. It fixes $t$
and sends $x_w$ to $x_{\Phi(w)}$, so it preserves the arithmetic
splitting field $k(t)(x_w:w\in\calW_L)$. Its restriction induces
a generator on the constant field and fixes $x_0$. Consequently
the arithmetic point stabilizer is $\langle\mu_d,\Phi\rangle$.
The block criterion of Section~\ref{sec:setup} gives the first
assertion.

Since $\Phi$ normalizes $\mu_d$, a given $w\ne0$ is fixed by some
element of $\mu_d\Phi$ exactly when $\Phi(w)\in\mu_d w$.
This is equivalent to $(w^d)^{q_0}=w^d$. The nonzero roots of $S$
are precisely the $w^d$ with $0\ne w\in\calW_L$, by
$S(Z^d)=L(Z)^d$. Now apply \eqref{eq:ef}.
\end{proof}

For instance, Frobenius permutes the three nonzero roots of
$X^4+X^2+X$ in a single cycle over $\F_2$. It fixes neither a
nonzero vector nor a line over $\F_2$. This verifies both tests
in the example of the introduction.

\begin{proposition}\label{prop:cycequiv}
Two polynomials $S_{d,L}$ and $S_{d',L'}$ of the same degree in
\eqref{eq:cycform} are $k$-linearly equivalent if and only if $d=d'$
and \eqref{eq:cycequiv} holds.
\end{proposition}
\begin{proof}
The order of the geometric point stabilizer is invariant under
linear equivalence. By the preceding proof this gives $d=d'$.
Write $S_{d',L'}(X)=a S_{d,L}(bX+c)+u$ with $a,b\in k^\times$ and
$c,u\in k$. When $d>1$, differentiating $S_{d,L}(Z^d)=L(Z)^d$
and cancelling $d Z^{d-1}$ gives
\[
            S_{d,L}'(Z^d)=L'(Z)R(Z^d)^{d-1}.
\]
Since $L'$ is a nonzero constant, every finite critical point maps
to zero, and zero is the only simple preimage of zero. The same
holds for $S_{d',L'}$, forcing $u=c=0$.
When $d=1$, additivity and the zero
constant term give $a S_{1,L}(c)+u=0$. In both cases monicity gives
$a=b^{-n}$, as desired. Conversely \eqref{eq:cycequiv} is a
$k$-linear equivalence.
\end{proof}

\section{Dihedral monodromy and the Galois closure}\label{sec:dihedral}
Assume now that $H_0$ is noncyclic. Proposition~\ref{prop:cyclotomy}
makes $J=D=C_e$ normal in $H_0$ and irreducible on $V^*$, hence
also on $V$. We have $e>2$. Indeed, $J=1$ would imply $H_0=1$,
and a tame cyclic group of order two has only one-dimensional
irreducible representations over $\F_p$. In dimension one $H_0$
would be cyclic.

\subsection{The order of the rotation group}
By Theorem~\ref{thm:genus} we can choose a coordinate $z$ on
$Y\simeq\Pone$ in which $D$ acts by $z\mapsto\zeta z$ for $\zeta^e=1$.
The two fixed points of $D$ are $0,\infty$. Since $D$ is normal,
$H_0$ preserves this pair. One of the two points lies over the
original infinity and has stabilizer $J=D$. Thus the subgroup
fixing the two points separately is $D$. Since $H_0$ is noncyclic
there is also an element interchanging them. It has the form
$z\mapsto c/z$, which becomes $z\mapsto1/z$ after scaling $z$.
Hence $H_0$ is dihedral of order $2e$. A target coordinate is
\begin{equation}\label{eq:dihtarget}
                          t=z^e+z^{-e}.
\end{equation}
This function has degree $2e$, is invariant, and has poles exactly at the two
points above infinity, so generates $\kk(Y)^{H_0}$. It differs from the old
target coordinate by an affine transformation.

Factor the map as $w=z^e$, $t=w+w^{-1}$. The first map is
unramified away from $0,\infty$. For odd $p$ the second has two
ramification points $w=\pm1$ with branch values $\pm2$ and tame
inertia $C_2$. For $p=2$ it has a single ramification point $w=1$.
The involution takes the local parameter $s=w-1$ to $s/(1+s)$,
so the jump is one.

Since $D$ is cyclic and acts irreducibly on $V$, the algebra $\F_p[D]$ is the
field $\F_n$. A generator of $D$ acts as multiplication by an element $\zeta$ of
order $e$ (possibly after choosing its inverse), and
\[
                         \operatorname{ord}_e(p)=r.
\]
A reflection conjugates that generator to its inverse. On the generated field
algebra it therefore induces the nontrivial order-two automorphism
$\zeta\mapsto\zeta^{-1}$. Since the automorphism group of the finite field is
cyclic of order $r$, we must have $r=2a$ for some $a\ge1$. Put $Q=p^a$, so
$n=Q^2$. The inversion relation implies $\zeta^Q=\zeta^{-1}$, hence
\begin{equation}\label{eq:rotateupper}
                             e\mid Q+1.
\end{equation}
On $V=\F_{Q^2}$ each reflection has the form $b\mapsto a_0 b^Q$.
Its square is the identity, so $a_0^{Q+1}=1$. The image of
$b\mapsto b^{Q-1}$ on $\F_{Q^2}^\times$ is the group of norm-one
elements. Hence $a_0 b^Q=b$ has a nonzero solution $b_0$, and the
whole fixed space is $b_0\F_Q$. Each reflection fixes $Q$ vectors.

By Lemma~\ref{lem:finitefix}, the finite inertia groups on the root set are
conjugate to these reflections. In odd characteristic each tame $C_2$
contributes $(n-Q)/2$ by Burnside's formula, and there are two such values. In
characteristic two the same orbit defect occurs at both lower levels of the
single wild $C_2$ point, so its different contribution is $n-Q$. In either case
\[
                         W=(n-1)-(n-Q)=Q-1.
\]
By \eqref{eq:wildsum} we have $Q-1\ge(Q^2-1)/e$, so $e\ge Q+1$.
Combining this with \eqref{eq:rotateupper} gives
\begin{equation}\label{eq:dihedralrigidity}
                   e=Q+1,\qquad H_0=\mathrm{Dih}_{2(Q+1)}.
\end{equation}
Equality in the lower bound of \eqref{eq:wildsum} gives $I_{\infty,2}=1$. Moreover
$Q>2$, since $Q=2$ would give $e=3=n-1$, contrary to the properness
of $D$ in Proposition~\ref{prop:cyclotomy}.

\subsection{The cover by translations}
The map $C\to Y$ has group $V$ of order $Q^2$. By
Lemma~\ref{lem:finitefix} it ramifies only at $z=0,\infty$. These
two points are conjugate under a reflection. Intersecting the lower
groups at infinity in $C\to T$ with $V$ yields $V_0=V_1=V$ and
$V_2=1$ at each point. Riemann--Hurwitz gives
\[
 2g(C)-2=-2Q^2+2\cdot2(Q^2-1),\qquad
                         g(C)=Q^2-1.
\]

\subsection{Artin--Schreier characters}
Set $K_z=\kk(z)$ and $\wp(h)=h^p-h$. Artin--Schreier theory
\cite[Ch.~III]{Stichtenoth} associates to a character
$\chi\colon V\to\F_p$ a class in $K_z/\wp(K_z)$. To see this,
choose $u$ in the extension with $\sigma(u)-u=\chi(\sigma)$ for
$\sigma\in V$. Such a $u$ can be obtained from an element $w$
of trace one by setting
\[
                   u=-\sum_{\sigma\in V}\chi(\sigma)\sigma(w).
\]
Then $h=u^p-u$ belongs to $K_z$. Changing $u$ by an element of
$K_z$ changes $h$ by an element of $\wp(K_z)$. The resulting map
from $V^*$ to $K_z/\wp(K_z)$ is linear and injective, since a
trivial class gives $u\in K_z$. For $\chi\ne0$ the equation
$u^p-u=h$ defines the subfield fixed by $\ker\chi$. These cyclic
subfields generate the full extension because the kernels intersect
trivially. Thus the image of $V^*$ determines $C\to Y$.

At both $0$ and $\infty$ the lower filtration of $V$ has one
jump, at one. The corresponding upper jump is also one. Compatibility
of upper numbering with quotients gives the same jump in every
cyclic subextension of degree $p$, with full inertia at both points.

To reduce a representative of an Artin--Schreier class, remove
its constant term and all partial-fraction terms whose pole orders
are divisible by $p$, including at infinity. Subtracting $g^p-g$
with a suitable leading coefficient replaces each such term by
one of smaller pole order. Constants lie in $\wp(\kk)$. The reduced
representative is unique, since the leading pole order of a nonconstant
$g^p-g$ at any pole is divisible by $p$.

A reduced pole of order $j$ gives a local extension of jump $j$.
Indeed, let $s$ be a base uniformizer and $v$ the normalized
valuation upstairs. The equation $u^p-u=h$ gives $p v(u)=-e j$,
where $e$ is the ramification index. Since $p\nmid j$, we have
$e=p$, $v(s)=p$ and $v(u)=-j$. Choose integers $l,k$ with $pl-jk=1$
and $1\le k<p$. Then $\pi=s^l u^k$ is a uniformizer. For the
generator $\sigma(u)=u+1$,
\[
          \frac{\sigma(\pi)-\pi}{\pi}=(1+1/u)^k-1
\]
has valuation $j$, as its first term is $k/u$. At a regular point
the equation has unit derivative in $u$ and gives no ramification.

Thus each nonzero class has a unique reduced representative
\begin{equation}\label{eq:aslinear}
                      Az+B/z,\qquad A,B\ne0.
\end{equation}
The coefficient pairs, together with $(0,0)$, form an
$r$-dimensional $\F_p$-subspace $\calW\subset\kk^2$. Both
coordinate projections are injective, since both poles occur in
every nonzero class.

\subsection{Rotation and reflection determine the character space}
The action of the dihedral group on $Y$ preserves the character space of $C\to
Y$, since $V$ is normal and the action lifts to $C$. Under pullback on the
$z$-line, a rotation and reflection act on coefficient pairs by
\[
 (A,B)\longmapsto (\zeta A,\zeta^{-1}B),\qquad
 (A,B)\longmapsto (B,A).
\]
By \eqref{eq:dihedralrigidity}, $\operatorname{ord}_{Q+1}(p)=2a=r$
and $\zeta^Q=\zeta^{-1}$ for a primitive rotation. The first
projection of $\calW$ is stable under multiplication by
$\F_p[\zeta]=\F_{Q^2}$. Its dimension over $\F_p$ is $r$, so the
projection equals $A_0\F_{Q^2}$ for some $A_0\ne0$. The same
argument gives $B_0\F_{Q^2}$ for the second projection.

Since the first projection is injective, the space is the graph of an
$\F_p$-linear map from $A_0\F_{Q^2}$ to $B_0\F_{Q^2}$. Rotation invariance gives
the relation $\varphi(\zeta b)=\zeta^Q\varphi(b)$ in field coordinates. Because
$\zeta$ generates $\F_{Q^2}$ over $\F_p$, this extends by linearity to
$\varphi(cb)=c^Q\varphi(b)$ for every $c\in\F_{Q^2}$. Absorbing $\varphi(1)$
into the nonzero constant $B_0$, we get
\begin{equation}\label{eq:graph}
                 \calW=\{(A_0 b,B_0 b^Q):b\in\F_{Q^2}\}.
\end{equation}
Write $\beta=B_0/A_0$. Swapping the two coordinates of a pair
in \eqref{eq:graph} replaces $b$ by $\beta b^Q$. Taking $b=1$
shows first that $\beta\in\F_{Q^2}^\times$ and then, from the
second coordinate, that $\beta^{Q+1}=1$. Choose
$c\in\F_{Q^2}^\times$ with $c^{Q-1}=\beta^{-1}$. Replacing $b$ by
$cb$ makes both coefficients equal to $\gamma=A_0c=B_0c^Q$.
We obtain
\begin{equation}\label{eq:characterspace}
               \calW=\gamma\{(b,b^Q):b\in\F_{Q^2}\}.
\end{equation}

\subsection{Reconstruction of the Galois closure}
The space \eqref{eq:characterspace} is precisely the character space of the curve
\begin{equation}\label{eq:curve}
       C_\gamma:\qquad y^{Q^2}-y=\gamma z+\frac{\gamma^Q}{z^Q},
       \qquad \gamma\in\kk^\times,
\end{equation}
where the notation refers to its smooth projective normalization. Indeed, for
$b\in\F_{Q^2}$ put
\[
 u_b=\sum_{i=0}^{2a-1}(b y)^{p^i}.
\]
Telescoping gives $u_b^p-u_b=b(\gamma z+\gamma^Q/z^Q)$.
Modulo $\wp(K_z)$ a $Q$-th power has the same class as its base,
and $b^{1/Q}=b^Q$ in $\F_{Q^2}$. The reduced representative is
therefore $\gamma(bz+b^Q/z)$.

All the roots of \eqref{eq:curve} are translates of $y$ by
$\F_{Q^2}$. If the Galois group were a proper subgroup of this
additive group, some nonzero trace character
$v\mapsto\Tr_{\F_{Q^2}/\F_p}(bv)$ would vanish on it. Then
$u_b$ would be fixed, so its class would be trivial, contradicting
the two simple poles. The degree is thus $Q^2$, and the character
space is \eqref{eq:characterspace}. Taking the compositum of the
cyclic subfields identifies $C$ with $C_\gamma$ over the $z$-line.

The translations, rotations and a reflection lift to $C_\gamma$ as
follows.
\begin{equation}\label{eq:autos}
\begin{aligned}
 T_b(y,z)&=(y+b,z), &&b\in\F_{Q^2},\\
 R_\zeta(y,z)&=(\zeta y,\zeta z), &&\zeta^{Q+1}=1,\\
 \tau(y,z)&=(y^Q-\gamma/z,1/z).&
\end{aligned}
\end{equation}
For the rotations this follows from $\zeta^{Q^2}=\zeta$ and $\zeta^{-Q}=\zeta$.
To check the involution, set $v=y^Q-\gamma/z$. Equation \eqref{eq:curve} gives
\begin{equation}\label{eq:uv}
                    y^Q-v=\gamma/z,\qquad v^Q-y=\gamma z.
\end{equation}
Interchanging $y,v$ and replacing $z$ by $1/z$ preserves these
relations, giving $\tau^2=1$ and $\tau R_\zeta\tau^{-1}=R_{\zeta^{-1}}$.
Conjugation by a rotation or by $\tau$ preserves the translation
group. The maps in \eqref{eq:autos} thus generate
$\F_{Q^2}\rtimes \mathrm{Dih}_{2(Q+1)}$, of order $2Q^2(Q+1)$, the degree
of $C_\gamma\to T$.

Every complement to the translations is conjugate by a translation
to $\langle R_\zeta,\tau\rangle$, with $\zeta$ primitive. Indeed,
a lift of the rotation generator differs from $R_\zeta$ by a
translation. Since $1-R_\zeta$ is invertible on the translation
module, conjugating the complement by a translation makes those
lifts agree. A lift of inversion in the new complement differs
from $\tau$ by a translation normalizing $\langle R_\zeta\rangle$.
Conjugation by that translation acts trivially after projection
onto the $z$-line, and the rotation group projects injectively.
Hence the translation centralizes $R_\zeta$, so it is trivial.

\subsection{Invariant coordinates}
With the explicit complement in \eqref{eq:autos}, set
\begin{equation}\label{eq:coords}
          x=yv=y(y^Q-\gamma/z),\qquad t=z^{Q+1}+z^{-Q-1}.
\end{equation}
The reflection exchanges $y$ and $v$. A rotation multiplies them
by $\zeta$ and $\zeta^{-1}$, respectively. Thus $x$ is invariant
under the complement. To compute $[\kk(C_\gamma):\kk(x)]$, we
sum the pole orders of $x$. Both $y$ and $v$ are integral over
$\kk[z,z^{-1}]$ by \eqref{eq:curve} and \eqref{eq:uv}. At the
unique point above $z=\infty$ the pole order of $z$ is $Q^2$.
Equation~\eqref{eq:curve} then forces $y$ to have pole order one,
and \eqref{eq:uv} gives pole order $Q$ for $v$. Over $z=0$ the
orders are interchanged by $\tau$. Thus $x$ has two poles of
order $Q+1$, giving degree $2(Q+1)=|H_0|$. Consequently
\[
                   \kk(C_\gamma)^{H_0}=\kk(x).
\]
Similarly, $t$ has poles of order $Q^2(Q+1)$ at the same two points, giving
degree $2Q^2(Q+1)=|G|$ and
\[
                   \kk(C_\gamma)^G=\kk(t).
\]
The reflection exchanges these poles. They give a single point
on each quotient, so $t$ is a polynomial in $x$ of degree $Q^2$,
and both changes from the original coordinates are affine.
The kernel of the action of $G$ on $G/H_0$ is trivial. Indeed,
any normal subgroup contained in $H_0$ commutes with $V$, since
its commutators with $V$ lie in $H_0\cap V=1$. Faithfulness of the
linear action now gives the assertion. Thus $C_\gamma$ is the
geometric Galois closure of this polynomial.

Conversely, for every $\gamma\ne0$ the calculation with $u_b$ gives
the full extension of degree $Q^2$ and two totally ramified points.
The same invariant functions give a polynomial of degree $Q^2$.
The rotation group acts irreducibly on $\F_{Q^2}$. Indeed,
$p^a\equiv-1\pmod{Q+1}$, and any proper divisor $j$ of $2a$
satisfies $j\le a$, so $p^j-1<Q+1$. Thus
$\operatorname{ord}_{Q+1}(p)=2a$. The affine action is primitive,
proving geometric indecomposability.

\section{The dihedral polynomials over the ground field}\label{sec:formula}
\subsection{A formula in Dickson polynomials}
We compute $t$ in \eqref{eq:coords} as a function of $x$. Put $u=y$,
$v=y^Q-\gamma/z$ as in \eqref{eq:uv}, and define
\[
                  P=x^Q+x-\gamma^2.
\]
Multiplying the two identities \eqref{eq:uv} gives
\[
 (u^Q-v)(v^Q-u)=\gamma^2=x^Q+x-u^{Q+1}-v^{Q+1},
\]
so $P=u^{Q+1}+v^{Q+1}$ and $u^{Q+1}v^{Q+1}=x^{Q+1}$. By the Dickson identity
\eqref{eq:dicksonsum},
\[
 D_{Q-1}(P,x^{Q+1})=u^{Q^2-1}+v^{Q^2-1}.
\]
Taking $(Q+1)$-st powers in \eqref{eq:uv} and adding gives
\begin{align*}
 \gamma^{Q+1}t
 &= (u^Q-v)^{Q+1}+(v^Q-u)^{Q+1}\\
 &= u^{Q^2+Q}+v^{Q^2+Q}+u^{Q+1}+v^{Q+1}\\ 
 &\hspace{2em}{}-2x^Q-u^{Q^2}v-v^{Q^2}u\\
 &= P^Q+P-2x^Q-xD_{Q-1}(P,x^{Q+1}).
\end{align*}
Therefore
\begin{equation}\label{eq:fgamma}
 t=f_\gamma(x)=\frac{P^Q+P-2x^Q-xD_{Q-1}(P,x^{Q+1})}{\gamma^{Q+1}}.
\end{equation}

The weighted homogeneity of $D_j$, namely $D_j(cS,c^2T)=c^jD_j(S,T)$, follows
from \eqref{eq:dicksonrec}. Set $m=\gamma^{2-2Q}$ and put $x=-\gamma^2 X$. Then
\[
 P=-\gamma^{2Q}(X^Q+mX+m),\qquad x^{Q+1}=\gamma^{4Q}mX^{Q+1}.
\]
Since $Q-1$ is even for odd characteristic and signs disappear for $p=2$,
substitution in \eqref{eq:fgamma} gives
\begin{equation}\label{eq:scaledfgamma}
 f_\gamma(-\gamma^2 X)=-\gamma^{2Q^2-Q-1}F_m(X),
\end{equation}
where $F_m$ is the monic polynomial in \eqref{eq:mainfamily}.
Every $m\in\kk^\times$ arises in this way because $\kk$ is
algebraically closed.

\subsection{The formula of Guralnick and M\"uller}
Assume $p$ is odd. Write
\[
 S=X^Q+mX+m,\qquad B_m=X^Q-mX+m,\qquad A_m=B_m^2+4m^2X.
\]
Then $A_m=S^2-4mX^{Q+1}$. In a splitting field of $U^2-SU+mX^{Q+1}$, let its
roots be $u_1,v_1$. By Frobenius and \eqref{eq:dicksonsum},
\[
 A_m^{(Q+1)/2}=(u_1-v_1)^{Q+1}
             =S^{Q+1}-2mX^{Q+1}D_{Q-1}(S,mX^{Q+1}).
\]
Also, expanding by Frobenius gives
\[
 S^{Q+1}+B_m^Q(X^Q-mX-m)
    =2X^Q(X^{Q^2}+m^{Q+1}X+m^Q+m^{Q+1}).
\]
Subtracting the Dickson term and dividing by $2X^Q$ yields
\begin{equation}\label{eq:gm}
 F_m(X)=\frac{A_m(X)^{(Q+1)/2}+B_m(X)^Q(X^Q-mX-m)}{2X^Q}.
\end{equation}
This is the expression of Guralnick and M\"uller
\cite[Theorem~1.4]{GM}. The recurrence in \eqref{eq:mainfamily}
expresses it as a polynomial and works in characteristic two as
well, where $D_0=0$.

\subsection{Rigidity of the parameter}
Four coefficients of $F_m$ determine the parameter and the
affine changes of coordinates. This will allow us to descend the
normal form from $\kk$ to $k$.

\begin{lemma}[Parameter rigidity]\label{lem:rigid}
Fix $Q>2$. For $m,\lambda\in\kk^\times$ and $a,c\in\kk^\times$, $b,d\in\kk$, suppose
\begin{equation}\label{eq:affineeq}
                   F_\lambda(aX+b)=cF_m(X)+d.
\end{equation}
Then $\lambda=m$ and $a=c=1$, $b=d=0$.
\end{lemma}
\begin{proof}
Put $N=Q^2$, $M=N-Q+1$ and $J_*=N-2Q+1$. By the recurrence, every monomial of
$D_{Q-1}(S,T)$ has the form $c_i S^{Q-1-2i}T^i$ for $i\ge0$, and the leading
term is $S^{Q-1}$ with coefficient one. Substitute $S=X^Q+mX+m$, $T=mX^{Q+1}$
into \eqref{eq:mainfamily}. In $X D_{Q-1}(S,T)$, choose the term with
$T$-exponent $i$, and select $j$ linear terms $mX$ and $k$ constant terms $m$ in
the expansion of $S^{Q-1-2i}$. Its degree is
\[
          M-(i+j)(Q-1)-kQ.
\]
The largest degree in the Dickson contribution is therefore $M$,
with coefficient $-m$. Since $Q>2$ the drop from $M$ cannot equal
one, and a drop of $Q$ requires $i=j=0$ and $k=1$. Indeed, $Q-1$
does not divide $Q$. The coefficient at degree $J_*=M-Q$ is then
$-m(Q-1)m=m^2$. Since $J_*>1$, the terms of degree at most one in
\eqref{eq:mainfamily} leave these coefficients unchanged. Thus
\begin{equation}\label{eq:coeffs}
 [X^N]F_m=1,\quad [X^M]F_m=-m,\quad
 [X^{M-1}]F_m=0,\quad [X^{J_*}]F_m=m^2,
\end{equation}
with no degrees strictly between $M$ and $N$.

Comparison of $X^N$ in \eqref{eq:affineeq} gives $c=a^N$. The leading term
$(aX+b)^N$ has no intermediate terms, since $N$ is a power of $p$. At degree
$M-1$, only the term $-\lambda(aX+b)^M$ on the left can contribute, and its
coefficient is $-\lambda M a^{M-1}b$. On the right it is zero. Since
$M\equiv1\pmod p$ and $\lambda,a\ne0$, we obtain $b=0$. Comparison at degree $M$
then gives
\[
                      \lambda=m a^{N-M}=m a^{Q-1}.
\]
Comparison at degree $J_*$ gives
\[
 \lambda^2 a^{J_*}=m^2 a^N,
 \qquad\text{so}\qquad a^{2(Q-1)+J_*}=a^N.
\]
Since $2(Q-1)+J_*=N-1$, we have $a=1$, $\lambda=m$ and $c=1$.
The constant terms now give $d=0$.
\end{proof}

Write $f=A_1\circ F_m\circ A_2\in k[X]$ with affine transformations
$A_i$ over $\kk$. Applying the $q_0$-power Frobenius to coefficients
gives
\[
 A_1\circ F_m\circ A_2=A_1^{(q_0)}\circ F_{m^{q_0}}\circ A_2^{(q_0)}.
\]
Rearranging gives an equivalence between $F_m$ and $F_{m^{q_0}}$.
Lemma~\ref{lem:rigid} forces $m^{q_0}=m$ and both changes of
coordinates in that equivalence to be the identity. Thus
$A_i^{(q_0)}=A_i$ and the parameters of the equivalence all lie
in $k$.

\subsection{The Frobenius action and exceptionality}\label{sec:dihefeq}
For $m\in k^\times$ choose $\gamma\in\kk^\times$ with
$\gamma^{2-2Q}=m$. We compute the action of Frobenius on the
translation group of $C_\gamma$. Put
\[
 c=\gamma^{q_0-1},\qquad \varepsilon=c^{Q-1}.
\]
The rationality of $m$ implies $c^{2(Q-1)}=1$. Hence $\varepsilon^2=1$ (in
characteristic two $\varepsilon=1$). Choose $\eta\in\kk^\times$ with
$\eta^{Q+1}=\varepsilon$, and set $a=c\eta$. Then
\[
           a^{Q+1}=c^2\in\F_Q^\times,\qquad a\in\F_{Q^2}^\times.
\]
The second inclusion follows by raising the norm identity to the
power $Q-1$. Extend the $q_0$-power Frobenius on constants to the
function field of \eqref{eq:curve} by
\begin{equation}\label{eq:froblift}
                     \sigma(z)=\eta z,\qquad \sigma(y)=a y.
\end{equation}
To check the defining relation, use $a^{Q^2}=a$ and
\[
 c\eta=a,\qquad c^Q\eta^{-Q}=c\eta=a
\]
from the choice of $\eta$. Both sides of \eqref{eq:curve} are
multiplied by $a$. Since Frobenius on $\kk$ and both scalings are
bijective, $\sigma$ is an automorphism.

Using $a^Q=c/\eta$ in \eqref{eq:uv} gives $\sigma(v)=a^Q v$,
so $\sigma(x)=c^2x$ and $\sigma(t)=\varepsilon t$. By
\eqref{eq:scaledfgamma} the normalized source and target are
\[
                    X=-x/\gamma^2,\qquad T_0=-t/\gamma^{2Q^2-Q-1}.
\]
Both are fixed by $\sigma$, since
$c^{2Q^2-Q-1}=\varepsilon^{2Q+1}=\varepsilon$. Thus $\sigma$
fixes the chosen root $X$ of $F_m(X)-T_0$ and permutes all the
roots. It restricts to the arithmetic splitting field over $k(T_0)$
and induces Frobenius on its constants.

Conjugation by $\sigma$ takes $T_b$ to $T_{a^{-1}b^{q_0}}$.
Indeed, applying $\sigma T_b$ to $y$ gives $ay+b^{q_0}$,
which equals $T_{a^{-1}b^{q_0}}\sigma(y)$. Rotations act on the
translation labels by the norm-one scalars, and the reflection
acts by $b\mapsto b^Q$. The elements of the resulting Frobenius
coset are therefore
\begin{equation}\label{eq:wholecoset}
 b\longmapsto a^{-1}\zeta b^{q_0},\qquad
 b\longmapsto a^{-1}\zeta b^{q_0 Q},\qquad \zeta^{Q+1}=1.
\end{equation}

Let $\Norm(b)=b^{Q+1}$ denote the norm $\F_{Q^2}^\times\to\F_Q^\times$. If a map
in \eqref{eq:wholecoset} fixes a nonzero $b$, taking norms gives
\[
                         \Norm(b)^{q_0-1}=c^2.
\]
The same equation holds for the second type because raising an element of $\F_Q$
to $Q$ is the identity. Conversely, if $w\in\F_Q^\times$ satisfies
$w^{q_0-1}=c^2$, choose $b$ with $\Norm(b)=w$, possible by norm surjectivity.
Then $\zeta=a b^{1-q_0}$ has norm one, and the first type in
\eqref{eq:wholecoset} fixes $b$. Thus the complete generator coset is
fixed-point-free on nonzero vectors if and only if
\[
                         c^2\notin (\F_Q^\times)^{q_0-1}.
\]
Put $g=\gamma^2$, so $m=g^{1-Q}$ and $c^2=g^{q_0-1}$. We can
translate the condition back to $k$ using
\begin{align*}
 c^2\in(\F_Q^\times)^{q_0-1}
 &\iff g/w\in k^\times\ \text{for some }w\in\F_Q^\times\\
 &\iff m\in(k^\times)^{Q-1}.
\end{align*}
For the last equivalence use $w^{Q-1}=1$ in one direction. In the
other, if $m=s^{1-Q}$ with $s\in k^\times$, take $w=g/s$.
By \eqref{eq:ef}, exceptionality is therefore equivalent to
\eqref{eq:mainparam}. Since $k^\times$ is cyclic, the test can
also be written
\[
        m^{(q_0-1)/\gcd(q_0-1,Q-1)}\ne1.
\]

\section{Proof of the classification}
\begin{proof}[Proof of Theorem~\ref{thm:genus-main}]
Theorem~\ref{thm:genus} gives $g(C/V)=0$. In the cyclic case,
Section~\ref{sec:cyclic} gives $H_0=J$ of order prime to $p$.
Otherwise the action on $C/V$ is dihedral and
\eqref{eq:dihedralrigidity} gives $r=2a$ and $|H_0|=2(p^a+1)$
with $p^a>2$.
\end{proof}

\begin{proof}[Proof of Theorem~\ref{thm:main}]
Linear changes over $k$ preserve both exceptionality and
indecomposability over $k$. If $f'=0$, every exponent of $f$ is
divisible by $p$, so $f(X)=g(X^p)$ with $g\in k[X]$.
Indecomposability forces $g$ to have degree one. Conversely,
$X^p$ has prime degree and permutes every finite extension of $k$.

For separable $f$, Theorem~\ref{thm:genus-main} gives two possible
geometric point stabilizers. The cyclic case gives the normal forms
\eqref{eq:cycform} over $k$. Propositions~\ref{prop:cyctest} and
\ref{prop:cycequiv} give both directions of the classification and
the equivalence relation in \textup{(ii)}.

In the dihedral case Section~\ref{sec:dihedral} gives
\eqref{eq:curve} and the quotient coordinates \eqref{eq:coords}.
Equation~\eqref{eq:scaledfgamma} converts them into $F_m$, and
Lemma~\ref{lem:rigid} gives uniqueness of $m$ and descent to $k$.
Conversely every $F_m$ with $m\ne0$ comes from these coordinates and
is geometrically indecomposable. Section~\ref{sec:dihefeq} proves
that it is exceptional exactly under \eqref{eq:mainparam}.

Separability distinguishes \textup{(i)} from the other two cases.
Linear equivalence preserves the geometric point stabilizer up to
isomorphism, separating \textup{(ii)} from \textup{(iii)}.
\end{proof}

\begin{corollary}
If $r$ is odd, every indecomposable exceptional polynomial of degree
$p^r$ is $k$-linearly equivalent to an additive or subadditive
polynomial. If $r=2a$ and $Q=p^a>2$, the number of $k$-linear
equivalence classes with dihedral point stabilizer is
\[
               (q_0-1)-\frac{q_0-1}{\gcd(q_0-1,Q-1)}.
\]
\end{corollary}
\begin{proof}
The dihedral case requires $r$ even. When it occurs, its parameters
are the elements outside the subgroup $(k^\times)^{Q-1}$, which
has order $(q_0-1)/\gcd(q_0-1,Q-1)$. Distinct parameters give
distinct classes by Lemma~\ref{lem:rigid}.
\end{proof}

For example, take $k=\F_Q$ with $Q=2^{12}$. Since
$(k^\times)^{Q-1}=\{1\}$, the family \eqref{eq:mainfamily} gives
$4094$ inequivalent indecomposable exceptional polynomials of degree
$2^{24}$. Each geometric Galois closure has genus $2^{24}-1$,
while its quotient by the translations has genus zero.


\begin{thebibliography}{9}
\bibitem{DD} T. Dokchitser and V. Dokchitser, Quotients of hyperelliptic curves
and \'etale cohomology, \emph{Quart. J. Math.} \textbf{69} (2018), 747--768.
\mbox{\doi{10.1093/qmath/hax053}}.
\bibitem{FGS} M. D. Fried, R. M. Guralnick, and J. Saxl, Schur covers and
Carlitz's conjecture, \emph{Israel J. Math.} \textbf{82} (1993), 157--225.
\doi{10.1007/BF02808112}.
\bibitem{GM} R. M. Guralnick and P. M\"uller, Exceptional polynomials of affine
type, \emph{J. Algebra} \textbf{194} (1997), 429--454.
\doi{10.1006/jabr.1997.7028}.
\bibitem{GRZ} R. M. Guralnick, J. Rosenberg, and M. E. Zieve, A new family of
exceptional polynomials in characteristic two, \emph{Ann. of Math. (2)}
\textbf{172} (2010), 1361--1390. \doi{10.4007/annals.2010.172.1361}.
\bibitem{GTZ} R. M. Guralnick, T. J. Tucker, and M. E. Zieve,
Exceptional covers and bijections on rational points,
\emph{Int. Math. Res. Not. IMRN} (2007), Art. ID rnm004.
\mbox{\doi{10.1093/imrn/rnm004}}.
\bibitem{Lenstra} H. W. Lenstra, Jr., Automorphisms of finite fields, \emph{J.
Number Theory} \textbf{34} (1990), 33--40. \doi{10.1016/0022-314X(90)90050-2}.
\bibitem{McConnel} R. McConnel, Pseudo-ordered polynomials over a finite field,
\emph{Acta Arith.} \textbf{8} (1963), 127--151.
\doi{10.4064/aa-8-2-127-151}.
\bibitem{Serre} J.-P. Serre, \emph{Local Fields}, Grad. Texts in Math.
\textbf{67}, Springer-Verlag, New York, 1979.
\bibitem{Stichtenoth} H. Stichtenoth, \emph{Algebraic Function Fields and
Codes}, 2nd ed., Grad. Texts in Math. \textbf{254}, Springer-Verlag, Berlin,
2009.
\end{thebibliography}
\end{document}